%% file: main.tex
\documentclass[10pt]{amsart}
\input{preamble.tex}

\begin{document}

\title[Undecidable $4$-manifold properties from a fundamental group presentation]{Undecidable $4$-manifold properties from a finite fundamental group presentation}

\author{Valentina Bais}
\address{Max Planck Institute for Mathematics - Bonn}
\email{bais@mpim-bonn.mpg.de}


\begin{abstract}
We show that there is no algorithm that takes as input a finite presentation for a group and outputs whether the presented group $G$ is the fundamental group of a closed connected orientable smooth $4$-manifold $M$ with one of the following properties: $\chi(M)=k$ for a fixed integer $k$, $M$ is parallelizable, $M$ is a rational homology $4$-sphere.
\end{abstract}

\maketitle

\kern-12pt

\section*{Introduction}
In this short note, we prove the following result.
\begin{thm}\label{thm:main}
    There exists no algorithm that takes as input a finite presentation of a group and outputs whether the presented group \(G\) is the fundamental group of a closed connected orientable smooth \(4\)-manifold satisfying one of the following properties: 
    \begin{enumerate}
        \item $\chi(M)=k$ for a fixed integer $k\in \Z$;
        \item $M$ is parallelizable;
        \item $M$ is a rational homology $4$-sphere.
    \end{enumerate}
\end{thm}
\begin{remark}
 Theorem \ref{thm:main} implies that there is no finite list of conditions that determines whether a finitely presented group $G$ is the fundamental group of a closed connected orientable smooth $4$-manifold with one of the above properties and which can be computed in finite time from a given presentation of $G$.
\end{remark}
Recall that a smooth $n$-manifold is \textsl{parallelizable} if its tangent bundle is trivial. Johnson and Walton showed in \cite{JW} that, for any integer $n\geq 5$, any finitely presented group arises as the fundamental group of a closed connected parallelizable $n$-manifold. On the other hand, understanding what groups are the fundamental groups of parallelizable $n$-manifolds is essentially trivial for $n \leq 2$, while every $3$-manifold group is the fundamental group of a parallelizable $3$-manifold since all orientable $3$-manifolds are parallelizable \cite{S}. Moving to the $4$-dimensional world, parallelizability is characterized by the vanishing of three well known topological invariants, as stated in following result by Dold and Whitney, see \cite{DW} and \cite{B}.

\begin{theorem}[Dold--Whitney]\label{thm:dold}
A closed connected orientable smooth $4$-manifold $M$ is parallelizable if and only if 
\[\chi(M)=0, \quad w_2(M)=0, \quad \sigma(M)=0,\]
where $w_2$ and $\sigma$ respectively denote the second Stiefel--Whitney class and the signature.
\end{theorem}
Johnson and Walton provide an incomplete list of necessary conditions for a finitely presented group to be a parallelizable $4$-manifold group, as well as some obstructions, see \cite[Theorem B and Theorem C]{JW}. Our main result implies that finding a complete list of conditions which are computable from a finite presentation is impossible. We also remark that a classical construction by Dehn shows that any finitely presented group is the fundamental group of a closed orientable smooth $4$-manifold $M$ with trivial signature and second Stiefel--Whitney class, see again \cite{BW}. In particular, such $M$ is stably parallelizable, i.e. its tangent bundle becomes trivial after taking the direct sum with a trivial rank one bundle.

\subsection*{AI statement:} I was initially interested in understanding which finite presentations correspond to fundamental groups of closed connected parallelizable $4$-manifolds, so I asked Johnny Nicholson (out of curiosity) to see if some AI model could say something about the decidability of this problem. ChatGPT 6 then pointed out the existence of the Collins--Miller construction in Theorem \ref{thm:pres} and sketched a proof for the second item of Theorem \ref{thm:main}. I then noticed that this could be made more general and wrote the note in its current form.

I just want to mention that it took me two months to decide whether or not to post this on arXiv. This was the first time an AI model gave a reasonable answer to one of my questions and honestly I was not expecting it. This will also probably be the last time I ask an AI to solve a question for me, since I recently decided to become a member of the Association for Human Mathematics. I strongly believe that mathematics should be about sharing human understanding. That's why, in the end, I am making this note public, since it is just a beautiful (in my opinion) consequence of previous work by Collins--Miller and Bridson--Wilton.

\subsection*{Acknowledgments} I am grateful to Marc Kegel, Johnny Nicholson, Peter Teichner and Daniele Zuddas for their interest in the topic and for useful comments on a first draft of this note. The third item of Theorem \ref{thm:main} was added following a discussion with Peter Teichner. 

\section{Collins--Miller construction}
In this section, we introduce the main ingredient for the proof of Theorem \ref{thm:main}, which is a construction of Collins and Miller, see \cite{CM}.

\begin{theorem}[Collins--Miller construction]\label{thm:pres}
    There exists an infinite sequence of group presentations
    \[\mathcal{Q}=\{Q_n=\langle x_1, \dots,x_g\mid r_1(n),\dots,r_m(n)\rangle\}_{n \in \N}\]
    with the following properties:
    \begin{enumerate}
        \item the group presented by $Q_n$ is perfect for every $n \in \N$;
        \item  there is no algorithm that decides which elements $Q_n$ in the family $\mathcal{Q}$ are trivial;
        \item if $Q_n$ is not trivial for some $n \in \N$, then $H_2(Q_n;\Q)\neq 0$.
    \end{enumerate}
\end{theorem}

    This follows from the Collins--Miller construction in \cite{CM} and is presented in this form in \cite[Theorem 3.1]{BW}. In particular, Item 1 and 3 follow from \cite[Addendum 3.2]{BW}.

For any finite presentation $Q_n$ from Theorem \ref{thm:pres} and any finitely presented group 
\[H=\langle y_1, \dots, y_h \mid s_1, \dots, s_k \rangle \]

one gets an induced finite presentation for the product  
\[G_n=Q_n \times H=\langle x_1, \dots, x_g, y_1, \dots, y_h \mid r_1(n), \dots, r_m(n), s_1, \dots, s_k,[x_1,y_1], \dots, [x_g,y_h] \rangle.\]
We prove the following properties for the given presentations $G_n$ and the corresponding groups.
\begin{proposition}\label{lem:g}
    The presentations $G_n$ satisfy the following properties:
    \begin{enumerate}
        \item $b_1(G_n)=b_1(H)$;
        \item if $Q_n$ from Theorem \ref{thm:pres} is not trivial, then \[b_2(G_n)=b_2(Q_n)+b_2(H)>0;\]
        \item if $H=Q_n^{k-1}$ for some integer $k \geq 1$ and $Q_n$ is not trivial, then \[b_2(G_n)=k \cdot b_2(Q_n)\geq k.\]
    \end{enumerate}
\end{proposition}
\begin{proof}
Since $Q_n$ is perfect for every $n \in \N$, it follows that there is an isomorphism
\[H_1(G_n;\Z)\cong H_1(H;\Z).\]
 This proves item 1. The Künneth formula and the fact that $b_1(Q_n)=0$ give the identification 
\[H_2(G_n;\Q)\cong H_2(Q_n;\Q)\oplus H_2(H;\Q).\] In particular, $b_2(G_n)=b_2(Q_n)+b_2(H)$ and the second part of the statement follows again from Theorem \ref{thm:pres}. Item 3 is a direct consequence of item 2 and Theorem \ref{thm:pres}.
\end{proof}
\section{Proofs of the main results}
This section contains the proofs of the main results in this note. We start with the following key observation.

\begin{lemma}\label{lem:estimate}
    Let $M$ be a closed connected orientable smooth $4$-manifold with fundamental group $G=\pi_1(M)$. We have the following lower bound for the Euler characteristics of $M$:
    \[\chi(M) \geq 2-2b_1(G)+b_2(G).\]
\end{lemma}
\begin{proof}
    Let $M$ be a closed connected orientable smooth $4$-manifold. Poincar\'e duality gives
\begin{equation}\label{eq:chi}
\chi(M)=2-2b_1(M)+b_2(M).
\end{equation}
Let $c_M \colon M \rightarrow K(G,1)$ be the classifying map of the universal cover of $M$, where $G=\pi_1(M)$. Using the Hopf exact sequence 
\[\pi_2(M) \xlongrightarrow{h} H_2(M;\Z) \xlongrightarrow{c_{M*}} H_2(K(G,1);\Z)=H_2(G;\Z) \longrightarrow 0,\] one can see that $c_M$ induces a surjection
\[H_2(M;\Q) \longrightarrow H_2(G;\Q)\]
and hence
\[b_2(M) \geq b_2(G).\]
Here, $h$ is the Hurewicz homomorphism. Combined with \ref{eq:chi} and the fact that $c_M$ induces an isomorphism between first homology groups, this yields the desired inequality.
\end{proof}
We are now ready to prove our main result.
\begin{proof}[Proof of Theorem \ref{thm:main}]
For every integer $k \geq 0$, denote by $F_k$ the free group with $k$ generators. We show that the following conditions are equivalent:
\begin{enumerate}
    \item the finitely presented group $Q_n$ from Theorem \ref{thm:pres} is trivial;
    \item for any two integers $k_1 \geq 1$, $k_2 \geq 0$, $Q_n^{k_1} \times F_{k_2}$ is the fundamental group of a closed connected orientable smooth $4$-manifold $M$ with $\chi(M)=1+k_1-2k_2$;
    \item $Q_n \times \Z$ is the fundamental group of a closed connected parallelizable $4$-manifold;
    \item $Q_n$ is the fundamental group of a rational homology $4$-sphere.
\end{enumerate}

An algorithm deciding whether or not a given finitely presented group is the fundamental group of a closed connected orientable smooth $4$-manifold $M$ with one of the above properties would decide triviality in the Collins--Miller family of Theorem \ref{thm:pres}, contradicting its defining undecidability property.

We now show the above claimed equivalences. Fix two integers $k_1 \geq 1$ and $k_2\geq 0$. If $Q_n$ is the trivial group, then \[Q_n^{k_1} \times F_{k_2}\cong F_{k_2} \cong \pi_1(\#_{k_1} \mathbb{CP}^2\#_{k_2} S^1 \times S^3),\] where $\chi(\#_{k_1} \mathbb{CP}^2\#_{k_2} S^1 \times S^3)=1+k_1-2k_2$. On the other hand, if $Q_n$ is not trivial, then Proposition \ref{lem:g} implies that \[b_2(Q_n^{k_1} \times F_{k_2})=k_1\cdot b_2(Q_n)\geq k_1\quad \text{and} \quad b_1(Q_n^{k_1} \times F_{k_2})=k_2.\] In particular, by Lemma \ref{lem:estimate}, any closed connected orientable smooth $4$-manifold $M$ with $\pi_1(M)\cong Q_n^{k_1} \times F_{k_2}$ satisfies
\begin{equation}\label{eq:proof}
    \chi(M)\geq 2-2k_2+k_1 > 1+k_1-2k_2.
\end{equation}
This proves that item 1 is equivalent to item 2.

We now show the equivalence between item 1 and 3. If $Q_n$ is trivial, then \[Q_n \times \Z \cong \Z \cong \pi_1(S^1 \times S^3)\] and $S^1 \times S^3$ is parallelizable. On the other hand, if $Q_n$ is not trivial, then any closed connected orientable smooth $4$-manifold $M$ with $\pi_1(M)\cong Q_n \times \Z$ cannot satisfy $\chi(M)=0$ by Equation \ref{eq:proof}. In particular, such $4$-manifold $M$ is not parallelizable by Theorem \ref{thm:dold}.

We conclude by showing that item 1 is also equivalent to item 4. Indeed, if $Q_n$ is trivial, then it is isomorphic to the fundamental group of $S^4$, which is a rational homology $4$-sphere. If $Q_n$ is not trivial, then any closed connected orientable smooth $M$ with $\pi_1(M)\cong Q_n$ satisfies
\[\chi(M) >2\]
by Equation \ref{eq:proof} and hence it cannot be a rational homology $4$-sphere. This concludes our proof.
\end{proof}

\end{document}

%% file: preamble.tex
\usepackage[normalem]{ulem}
\usepackage{lineno}
\usepackage{soul}
\usepackage{graphicx}
\usepackage{xcolor}
\usepackage{amssymb, amsmath, amsthm, hyperref, euscript, color}
\usepackage[dvipsnames]{xcolor}
\usepackage{amscd}
\usepackage{tikz-cd}
\usepackage{bbm}
\usepackage{enumitem}
\usepackage[english]{babel}
\usepackage{mathtools}
\usepackage{makecell}

\numberwithin{equation}{section}

\newtheoremstyle{theor}{6pt plus 1pt minus 1pt}{6pt plus 1pt minus 1pt}{\slshape}{}{\bfseries}{.}{5pt plus 1pt minus 1pt}{}
\newtheoremstyle{def}{6pt plus 1pt minus 1pt}{6pt plus 1pt minus 1pt}{}{}{\bfseries}{.}{5pt plus 1pt minus 1pt}{}
\newtheoremstyle{rmk}{6pt plus 1pt minus 1pt}{6pt plus 1pt minus 1pt}{}{}{\bfseries}{.}{5pt plus 1pt minus 1pt}{}
\newtheoremstyle{claim}{6pt plus 1pt minus 1pt}{6pt plus 1pt minus 1pt}{\slshape}{}{\bfseries}{.}{5pt plus 1pt minus 1pt}{}

\theoremstyle{theor}
\newtheorem{newstatement}{newstatement}[section]
\newtheorem{lemma}[newstatement]{Lemma}
\newtheorem{theorem}[newstatement]{Theorem}

\newtheorem{proposition}[newstatement]{Proposition}

\theoremstyle{def}

\theoremstyle{rmk}
\newtheorem{remark}[newstatement]{Remark}

\newtheorem*{example*}{Example}

\theoremstyle{claim}

\theoremstyle{theor}
\newtheorem{thm}{Theorem}

\expandafter\let\expandafter\oldproof\csname\string\proof\endcsname
\let\oldendproof\endproof
\renewenvironment{proof}[1][\proofname]{%
  \oldproof[\slshape #1]%
}{\oldendproof}
\def\provedboxcontents#1{$\square$}

\makeatletter
\newsavebox\myboxA
\newsavebox\myboxB
\newlength\mylenA

\newcommand*\xoverline[2][0.75]{%
    \sbox{\myboxA}{$\m@th#2$}%
    \setbox\myboxB\null
    \ht\myboxB=\ht\myboxA%
    \dp\myboxB=\dp\myboxA%
    \wd\myboxB=#1\wd\myboxA
    \sbox\myboxB{$\m@th\overline{\copy\myboxB}$}
    \setlength\mylenA{\the\wd\myboxA}
    \addtolength\mylenA{-\the\wd\myboxB}%
    \ifdim\wd\myboxB<\wd\myboxA%
       \rlap{\hskip 0.5\mylenA\usebox\myboxB}{\usebox\myboxA}%
    \else
        \hskip -0.5\mylenA\rlap{\usebox\myboxA}{\hskip 0.5\mylenA\usebox\myboxB}%
    \fi}
\makeatother

\newcommand{\Q}{\mathbb{Q}}

\newcommand{\Z}{\mathbb{Z}}
\newcommand{\N}{\mathbb{N}}

\let\geq\geqslant
\let\leq\leqslant

\tikzcdset{every label/.append style = {font=\normalsize,inner sep=0.75ex}}
\tikzcdset{every matrix/.append style = {row sep=5ex,column sep=1em}}
